\documentclass{amsart}
\usepackage[a4paper,margin=27mm]{geometry}
\usepackage{amsmath,amssymb,amsthm,mathtools}
\usepackage{microtype}
\usepackage{xcolor}
\definecolor{Afill}{HTML}{F6BA7E}
\definecolor{Adark}{HTML}{D96B00}
\definecolor{Sblue}{HTML}{0000BF}
\usepackage{tikz}
\usepackage{graphicx}
\usepackage{hyperref}
\hypersetup{colorlinks=true,linkcolor=black,citecolor=black,urlcolor=blue}
\usepackage{listings}

\newtheorem{theorem}{Theorem}
\newtheorem{lemma}[theorem]{Lemma}
\newtheorem{proposition}[theorem]{Proposition}
\newtheorem{remark}[theorem]{Remark}
\newcommand{\Hh}{\mathcal H^1}

\newcommand{\R}{\mathbb R}
\newcommand{\N}{\mathbb N}

\title[Arbitrarily short connectors but no zero-length one]{A planar set that can be connected by arbitrarily short sets but by no zero-length set}

\author{Eugene Stepanov}
\address[Eugene Stepanov]{
	Dipartimento di Matematica, Universit\`a di Pisa,
	Largo Bruno Pontecorvo 5, 56127 Pisa, Italy
	\and
	St.Petersburg Branch of the Steklov Mathematical Institute of the Russian Academy of Sciences,
	St.Petersburg,
	Russian Federation
	\and
	HSE University, Moscow, Russian Federation
}
\email[Eugene Stepanov]{stepanov.eugene@gmail.com}
\author{Yana Teplitskaya}
\thanks{
E.S.\ acknowledges the MIUR Excellence Department Project awarded to the Department of Mathematics, University of Pisa, CUP I57G22000700001.
His work is also partially within the framework of HSE University Basic Research Program.
The work of Y.T. is supported by a ``Peter Beron i NIE-2025'' fellowship [KP-06-DB-3] from the Bulgarian National Science Fund and by the French National Research Agency (ANR) under grant ANR-21-CE40-0013-01 (project GeMfaceT).\\
We thank Emanuele Paolini for the kind communication and for producing
the explanatory Figure~\ref{fig:first-hundred}.
We are also grateful to Pascal Auscher, who suggested considering a function of two variables
during a talk by Y.T. at Universit\'e Paris-Saclay; this idea led to the function $u(x,t)$ used in the proofs.
OpenAI's ChatGPT 5.6 Sol was used extensively during the development of
the construction and the preparation of the manuscript. The authors take
full responsibility for all statements and proofs. Gemini was also used
in the preparation of Figure~\ref{fig:first-hundred}.
}
\address[Yana Teplitskaya]{
Institute of Mathematics and Informatics, Bulgarian Academy of Sciences,
Sofia, Bulgaria
\and
Laboratoire de Math\'ematiques d'Orsay, Universit\'e Paris-Saclay, CNRS, Orsay, France
}
\email[Yana Teplitskaya]{teplitskayayana@gmail.com}

\subjclass[2020]{Primary 49Q20; Secondary 28A75, 54D05}
\keywords{Steiner problem, minimal connections, Hausdorff measure, existence of minimizers}

\begin{document}

	\begin{abstract}
		We provide an example of a planar bounded open set with countably many connected components that can be connected by adding a set of arbitrarily small positive length (i.e.\ one-dimensional Hausdorff measure), but cannot be connected by adding any set of zero length. In particular this shows that
		the existence of a solution to the Steiner problem of finding a set of minimum length connecting a given set cannot be guaranteed when the latter is bounded but not compact. The example is a comb-like set with infinitely many teeth of variable profile tapering towards the base, and the announced property of this set depends critically on the density of teeth roots in the base. 
%
	\end{abstract}

	\maketitle

	\section{Introduction}
	For a metric space $X$ and an $A\subset X$, we define
		\[
		m(A):=\inf\left\{\Hh(S):S\subset X,\ S\cup A
		\text{ is connected}\right\}.
		\]
	The question, originally stated by Emanuele Paolini in the survey~\cite{Paolini2012} (see also~\cite[Question~2.3 in the preprint]{Teplitskaya2025}),
	asks whether there exists a set $A$ for which this infimum is not attained.
	In view of the general existence result for the Steiner problem~\cite{PaoliniStepanov2013} this cannot happen for compact $A$ when $X$ is proper and connected.
	It is however very easy to provide such an unbounded $A$ even in the plane $X=\R^2$
	(e.g.\ for $A$  one can take the union of the graph of the function $y=1/x$, $x>0$, and the $x$ axis on the Cartesian plane; here $A$ has exactly two connected components). Thus the original question
	was about finding a precompact $A$ (i.e.\ bounded if the ambient space $X$ is finite-dimensional normed).
	We give here a positive answer by constructing such a set $A$ in the plane $X=\R^2$,
	i.e.\ a counterexample to the existence of a solution to the Steiner problem for bounded sets. Namely, we prove the following result.

	\begin{theorem}\label{thm:main}
		There exists a bounded open set $A\subset(0,1)\times(1/2,1)$, with countably many connected components, such that
		\(
		m(A)=0,
		\)
		but there is no set $S\subset\R^2$ with $\Hh(S)=0$ such that $A\cup S$ is  connected. In other words, the minimization problem defining $m(A)$ has no solution.
	\end{theorem}

	The set $A$ we construct has countably many connected components. Moreover, we will show there can be no similar counterexample for precompact $A$ having only a finite number of connected components (in any proper connected metric space).
	Namely, we provide also the following statement generalizing the existence result for the Steiner problem
	from~\cite{PaoliniStepanov2013}.

		\begin{proposition}\label{prop:finite-components}
		Let $X$ be a proper connected metric space, and let $A\subset X$ be
		precompact. If $A$ has only finitely many connected components, then
		the infimum $m(A)$ is attained.
	\end{proposition}

\begin{figure}[ht]
	\centering
	\includegraphics[width=0.9\textwidth]{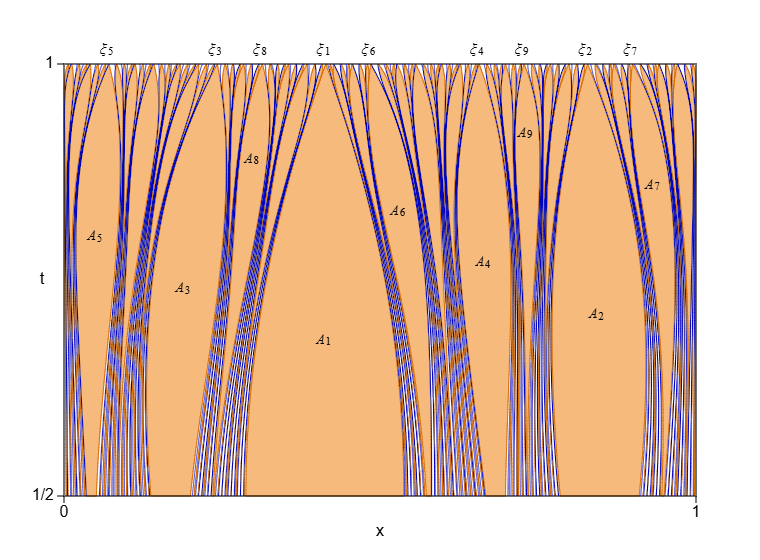}
	\caption{The first hundred components $A_1,\dots,A_{100}$ (orange sets) together with a sample of level curves of the function $u$ (blue curves).}
	\label{fig:first-hundred}
\end{figure}

	The counterexample we provide to prove Theorem~\ref{thm:main} is as follows.
Consider a countable set $D:=\{\xi_k\}_{k=1}^\infty\subset (0,1)$ enumerated without repetitions, i.e.\ $\xi_k\neq\xi_l$ for $k\neq l$.
For $t\in(1/2,1)$, $k\in \N$, $k\geq 1$, define
\begin{align*}
	a_k(t)&:=(1-t)\left(\xi_k+\sum_{\xi_j<\xi_k} t^j\right),
	\quad b_k(t):=a_k(t)+(1-t)t^k = (1-t)\left(\xi_k+\sum_{\xi_j\leq \xi_k} t^j\right),\\
	I_k(t)&:=(a_k(t),b_k(t)).
\intertext{Our counterexample is the set $A$ defined by}
	A&:=\bigcup_{k=1}^{\infty}A_k \quad \mbox{where } A_k:=\left\{(x,t):1/2<t<1,\ x\in I_k(t)\right\},
	\quad \mbox{see Figure~\ref{fig:first-hundred}}.
\end{align*}
We will show that $A$ has the properties announced in Theorem~\ref{thm:main} under suitable distribution of the ``labels'' $\{\xi_k\}$ over $(0,1)$
(for instance when they are equidistributed, so that one can take $\xi_k:=\{k\alpha\}$ for some $\alpha\in \R$ irrational, where  $\{\cdot\}$ denotes fractional part; this sequence being equidistributed in $(0,1)$ by Weyl's equidistribution theorem, see~\cite{kuipers1974uniform}).

The idea of the construction of intervals $I_k(t):=(a_k(t),b_k(t))$ corresponding to the ``labels'' $\xi_k$ comes from the
classical construction of
Denjoy counterexamples~\cite{Denjoy1932,Chen2019,Chen2026} in a totally different context of dynamical systems.

	\section{Construction and proofs}

The following easy assertions hold true.

	\begin{lemma}\label{lm_interv1}
		For every $t\in(1/2,1)$ the intervals $I_k(t)$ are pairwise disjoint subsets of $(0,1)$, and
		\[
		|I_k(t)|=(1-t)t^k,
		\qquad
		\sum_{k=1}^{\infty}|I_k(t)|=t.
		\]
		Moreover, each $A_k$ is open and path connected, and the sets $A_k$ are precisely the connected components of $A$.
	\end{lemma}

	\begin{proof}
		Clearly $0<a_k(t)<b_k(t)<1$ for all $t\in (1/2,1)$, and the functions $a_k,b_k\colon (1/2,1)\to (0,1)$
		are continuous, hence each $A_k$ which is a region between their graphs is open and path connected.

		If $\xi_k<\xi_l$, then
		\begin{align*}
			a_l(t)-b_k(t)
			&=(1-t)\left(\xi_l-\xi_k+\sum_{\xi_k<\xi_j<\xi_l}t^j\right)>0.
		\end{align*}
		Hence $I_k(t)\cap I_l(t)=\emptyset$ for $k\neq l$, and therefore also the sets $A_k$ are pairwise disjoint.
Each $A_k$ is connected, and both $A_k$ and $A\setminus A_k=\bigcup_{l\neq k}A_l$ are open. Hence $A_k$ is relatively open and closed in $A$, and therefore is a connected component of $A$. Since the sets $A_k$ cover $A$, they are precisely the connected components of $A$.
Finally, 		$|I_k(t)|=b_k(t)-a_k(t)=(1-t)t^k$,
		and therefore
		\[
		\sum_{k=1}^\infty |I_k(t)|=(1-t)\sum_{k=1}^\infty t^k=t,
		\]
		as claimed.
	\end{proof}

We further show that $A$ can be connected by adding a set of arbitrarily small positive length.

\begin{lemma}\label{lm_mA0}
For every $\varepsilon>0$ there is a compact set $S^\varepsilon\subset [0,1]\times (1/2,1)$ with $\Hh(S^\varepsilon)\le\varepsilon$ such that $A\cup S^\varepsilon$ is connected. In particular, one has
$m(A)=0$.
\end{lemma}

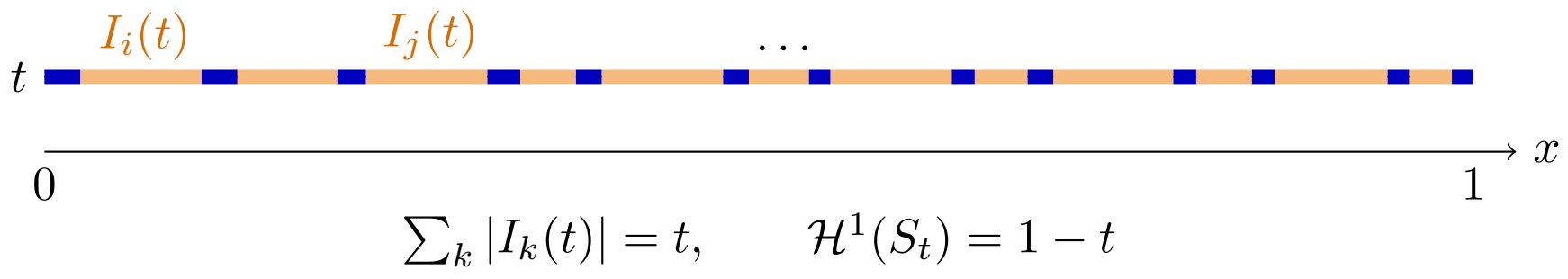
\begin{figure}[ht]
		\centering
		\begin{tikzpicture}[x=10.5cm,y=1cm]
			\draw[->] (0,0) -- (1.03,0) node[right] {$x$};
			\node[below] at (0,0) {$0$};
			\node[below] at (1,0) {$1$};
			\draw[densely dashed] (0,0.55)--(1,0.55);
			\node[left] at (0,0.55) {$t$};
			\foreach \a/\b in {0.025/0.11,0.135/0.205,0.225/0.31,0.333/0.372,0.39/0.475,0.493/0.535,0.55/0.635,0.651/0.688,0.706/0.79,0.806/0.845,0.861/0.94,0.955/0.985}{
				\draw[Afill,line width=3pt] (\a,0.55)--(\b,0.55);
			}
			\foreach \a/\b in {0/0.025,0.11/0.135,0.205/0.225,0.31/0.333,0.372/0.39,0.475/0.493,0.535/0.55,0.635/0.651,0.688/0.706,0.79/0.806,0.845/0.861,0.94/0.955,0.985/1}{
				\draw[Sblue,line width=3pt] (\a,0.55)--(\b,0.55);
			}
			\node[Adark,above] at (0.07,0.55) {$I_i(t)$};
			\node[Adark,above] at (0.27,0.55) {$I_j(t)$};
			\node[above] at (0.52,0.55) {$\cdots$};
			\node[below=25pt] at (0.50,0.55) {$\sum_k |I_k(t)|=t,\qquad \Hh(S_t)=1-t$};
		\end{tikzpicture}
		\caption{A schematic horizontal section. The orange intervals are the sections of the components $A_k$; the blue complement is the short connector $S_t$.}
		\label{fig:section}
	\end{figure}

\begin{proof}
	For each $t\in(1/2,1)$ let
	\[
	S_t :=\left([0,1]\setminus\bigcup_{k=1}^\infty I_k(t)\right)\times\{t\}.
	\]
Since $I_k(t)$ are open intervals, then $S_t$ is compact and its length is given by
	\[
	\Hh(S_t)=1-\sum_{k=1}^\infty |I_k(t)|=1-t
	\]
	in view of Lemma~\ref{lm_interv1}.
	Furthermore,
$A\cup S_t$ contains the entire horizontal segment $[0,1]\times\{t\}$ (see Figure~\ref{fig:section}). Every component $A_k$ meets this segment, hence $A\cup S_t$ is connected. For $\varepsilon>0$ we take $S^\varepsilon:=S_t$ with $t:=1-\min\{\varepsilon,1/4\}$, so that $\Hh(S^\varepsilon)=1-t\le\varepsilon$,
proving the claim.
\end{proof}

	It remains to show that no connector of zero length exists once one chooses appropriately the sequence $\{\xi_k\}$. To this aim we need some auxiliary constructions.
	Namely, define
	\begin{align*}
	f(y,t)&:=(1-t)\left(y+\sum_{\xi_j\leq y}t^j\right),\\
	u(x,t) &:= \inf\left\{ y\in [0,1]\colon f(y,t)\geq x\right\},
	\end{align*}
	for $x,y\in [0,1]$ and $t\in [1/2,1)$; the infimum is well defined, because $f(1,t)=1$.
	Note that for every $t\in[1/2,1)$ the function $f(\cdot,t)$ is strictly increasing and right-continuous. Writing
	\[f(y^-,t):=\lim_{z\to  y^-}f(z,t)\quad\mbox{ for $y\in(0,1]$ and }f(0^-,t):=0,\]
	we get $f(y^-,t)=f(y,t)$ for $y\notin D$, while $f(\xi_k^-,t)=a_k(t)<b_k(t)=f(\xi_k,t)$. Hence for $y:=u(x,t)$ one has
\begin{equation}\label{eq_ueq1}
	f(y^-,t)\le x\le f(y,t).
\end{equation}
In particular, since the jumps of $f(\cdot,t)$ do not exceed $(1-t)t<1-t$, one has $|f(u(x,t),t)-x|<1-t$.

The following assertions hold true.

	\begin{lemma}\label{lm_ucount1}
		One has $u(x,t)=\xi_k$ when $(x,t)\in A_k$.
	\end{lemma}

	\begin{proof}
	If $(x,t)\in A_k$, then	$x \in I_k(t)= (a_k(t), b_k(t))$. But $f(\xi_k, t) = b_k(t)>x$, and hence
    $u(x,t)\leq \xi_k$. On the other hand,
    if $y < \xi_k$, then $f(y, t) \leq a_k(t) < x$, which implies, $f(y,t)< x$ so that
    $u(x,t)\geq \xi_k$, concluding the proof.
	\end{proof}

\begin{lemma}\label{lm_uLip1}
	The function $u$ is Lipschitz continuous over each $[0,1]\times [1/2, \tau]$ with $1/2<\tau<1$.
\end{lemma}

\begin{proof}
For $0\le y_1<y_2\le 1$ and $t\in [1/2,\tau]$ one has
\begin{equation}\label{eq_ueq2}
	f(y_2,t)-f(y_1,t) = (1-t)\left((y_2-y_1) + \sum_{y_1 <\xi_j\leq y_2}t^j\right) \geq  (1-t)(y_2-y_1)\geq
	(1-\tau)(y_2-y_1),
\end{equation}
and letting $y_2\to y^-$ we also get $f(y^-,t)-f(y_1,t)\ge(1-\tau)(y-y_1)$ for $y_1<y$.
If $x_1<x_2$ and $y_i:=u(x_i,t)$, $i=1,2$, then $y_1\le y_2$, and if $y_1<y_2$, then by~\eqref{eq_ueq1} and the latter estimate
$x_2-x_1\ge f(y_2^-,t)-f(y_1,t)\ge(1-\tau)(y_2-y_1)$. Hence
\begin{equation}\label{eq_ueq3}
|u(x_2,t)-u(x_1,t)|\leq \frac{1}{1-\tau} |x_2-x_1|
\end{equation}
for $\{x_1,x_2\}\subset [0,1]$ and $t\in [1/2,\tau]$.

Further, termwise differentiation in the series defining $f$ is legitimate for $t\le\tau$, and hence
\begin{equation}\label{eq_ueq4}
	\begin{aligned}
		\left|\frac{\partial f}{\partial t} (y,t)\right| &=
		\left|-y - \sum_{\xi_j \leq y}t^j  + (1-t) \sum_{\xi_j \leq y}j t^{j-1} \right|\\
		& \leq 1+\sum_{j=1}^\infty t^j+(1-t)\sum_{j=1}^\infty j t^{j-1}\\
		&= 1+ \frac{t}{1-t} + (1-t) \frac{1}{(1-t)^2}
		= \frac{2}{1-t} \leq \frac{2}{1-\tau}.
	\end{aligned}
\end{equation}
Now let $x\in[0,1]$, $\{t_1,t_2\}\subset[1/2,\tau]$ and $y_i:=u(x,t_i)$, $i=1,2$.
Assuming without loss of generality $y_2>y_1$, by~\eqref{eq_ueq1} we have $f(y_2^-,t_2)\le x\le f(y_1,t_1)$,
and therefore, with the help of~\eqref{eq_ueq2} and~\eqref{eq_ueq4}, we arrive at
\[
(1-\tau)(y_2-y_1)\le f(y_2^-,t_2)-f(y_1,t_2)\le f(y_1,t_1)-f(y_1,t_2)\le \frac{2}{1-\tau} |t_2-t_1|.
\]
Thus
\begin{equation}\label{eq_ueq5}
	|u(x,t_2)-u(x,t_1)|\leq \frac{2}{(1-\tau)^2} |t_2-t_1|
\end{equation}
for $x\in [0,1]$ and $\{t_1,t_2\}\subset [1/2,\tau]$.
The claim being proven follows now immediately combining~\eqref{eq_ueq3} with~\eqref{eq_ueq5}.
\end{proof}

We will further say that the sequence $\{\xi_k\}$ has asymptotic distribution function $\rho$, if \[\lim_{j\to\infty}\frac{1}{j}\#\{1\le k\le j:\ \xi_k\le y\}=\rho(y)\quad\mbox{ for every $y\in[0,1]$}.\]
Note that for every continuous
nondecreasing $\rho\colon [0,1]\to [0,1]$ with $\rho(0)=0$ and $\rho(1)=1$ there is a sequence $\xi_k$ having $\rho$ as an
asymptotic distribution function,
e.g.\ $\xi_k:=\min\{y:\ \rho(y)\ge\{k\alpha\}\}$ with $\alpha$ irrational: these points lie in $(0,1)$ and are pairwise distinct, since $\rho(\xi_k)=\{k\alpha\}$, and $\xi_k\le y$ if and only if $\{k\alpha\}\le\rho(y)$, so that the claim follows from Weyl's equidistribution theorem~\cite{kuipers1974uniform}
(the sequence $\{k\alpha\}$ is equidistributed in $(0,1)$).

\begin{lemma}\label{lm_u1x0}
	If the sequence $\{\xi_k\}$ has asymptotic distribution function $\rho$, then
	\begin{equation}\label{eq:abel1}
		\lim_{t\to 1^-} f(y,t)=\rho(y)\qquad\text{for every } y\in[0,1].
	\end{equation}
	If, moreover, $\rho$ is continuous, then the convergence in~\eqref{eq:abel1} is uniform in $y\in [0,1]$.
\end{lemma}

\begin{proof}
Let
	\[
	\chi_k(y):=\mathbf 1_{\{\xi_k\leq y\}},
	\qquad
	n_j(y):=\sum_{k=1}^j \chi_k(y)
	=\#\{1\le k\le j:\xi_k\leq y\}.
	\]
	Since
	$\chi_j(y)=n_j(y)-n_{j-1}(y)$,
	then
	\begin{equation}\label{eq_sumest1}
		\sum_{\xi_j\leq y}t^j
		=\sum_{j=1}^\infty \chi_j(y) t^j
		=\sum_{j=1}^\infty \bigl(n_j(y)-n_{j-1}(y)\bigr)t^j
		=(1-t)\sum_{j=1}^\infty n_j(y)t^j.
	\end{equation}
	But
	$\lim_j n_j(y)/j= \rho(y)$ by the assumption on $\{\xi_k\}$,
	and hence
	\begin{equation}\label{eq_sumest2}
		n_j(y)=j\rho(y)+\alpha_j (y), \quad\mbox{where $\alpha_j(y) = o(j)$ as $j\to\infty$}.
	\end{equation}
	From~\eqref{eq_sumest1} and~\eqref{eq_sumest2} we get then
	\begin{equation}\label{eq_sumest2a}
		\begin{aligned}
			(1-t)\sum_{\xi_j\leq y}t^j
			&=(1-t)^2\sum_{j=1}^\infty n_j(y)t^j\\
			&=\rho(y)(1-t)^2\sum_{j=1}^\infty j t^j
			+(1-t)^2\sum_{j=1}^\infty \alpha_j(y) t^j\\
			& = \rho(y) t +(1-t)^2\sum_{j=1}^\infty \alpha_j(y) t^j,  \quad\mbox{because }
			\sum_{j=1}^\infty j t^j= \frac{t}{(1-t)^2}.
		\end{aligned}
	\end{equation}
	But since $\alpha_j(y) = o(j)$ as $j\to\infty$, choosing an arbitrary $\varepsilon>0$
	and an $m\in \N$ such that $|\alpha_j(y)|\leq \varepsilon j$ for all $j\ge m$, we get
	\begin{equation}\label{eq_sumest3}
		\begin{aligned}
			(1-t)^2\sum_{j=1}^\infty \alpha_j(y) t^j = 	(1-t)^2\sum_{j=1}^{m-1} \alpha_j(y) t^j +
			(1-t)^2\sum_{j=m}^\infty \alpha_j(y) t^j,
		\end{aligned}
	\end{equation}
	with
	\begin{equation}\label{eq_sumest4}
		\left|
		(1-t)^2\sum_{j=m}^\infty \alpha_j(y) t^j
		\right|\leq (1-t)^2\sum_{j=m}^\infty \varepsilon  j t^j \leq  \varepsilon (1-t)^2\sum_{j=1}^\infty   j t^j =\varepsilon   t.
	\end{equation}
	Since $\lim_{t\to 1} (1-t)^2\sum_{j=1}^{m-1} \alpha_j(y) t^j=0$, then
	\[
	\left|
	(1-t)^2\sum_{j=1}^{m-1} \alpha_j(y) t^j
	\right|\leq \varepsilon
	\]
	for all $t$ sufficiently close to $1$, and therefore for all such $t$ we get from~\eqref{eq_sumest3} and~\eqref{eq_sumest4} that
	\[
	\left|	(1-t)^2\sum_{j=1}^\infty \alpha_j(y) t^j
	\right|\leq 2\varepsilon .
	\]
	Since $\varepsilon>0$ is arbitrary, this means
	\[
	\lim_{t\to 1^-}
	(1-t)^2\sum_{j=1}^\infty \alpha_j(y) t^j
	=0.
	\]
	In view of~\eqref{eq_sumest2a} this gives~\eqref{eq:abel1}.

	Finally, suppose that $\rho$ is continuous. Then the convergence in~\eqref{eq:abel1} is uniform in $y\in [0,1]$, since $f(\cdot,t)$ is
	nondecreasing and the limit is continuous. In fact, given $\varepsilon>0$, take
	a $\delta >0$ such that $|\rho(s)-\rho(s')| <\varepsilon$ whenever $|s-s'|<\delta$ and the points
	$0=y_0<y_1<\dots<y_n=1$ with $|y_i-y_{i-1}|<\delta$. Let $\bar t  <1$ be such that
	$|f(y_i,t)-\rho(y_i)|<\varepsilon$ for all $i$ and all $t\in(\bar t ,1)$. For
	$y\in[y_{i-1},y_i]$ this gives
	\[\rho(y)-2\varepsilon<f(y_{i-1},t)\le f(y,t)\le f(y_i,t)<\rho(y)+2\varepsilon
	\quad \mbox{for
	all $t\in(\bar t ,1)$}
	\]
	in view of monotonicity of $f(\cdot,t)$, hence the limit in~\eqref{eq:abel1}
	is uniform in $y\in [0,1]$ as claimed which
	therefore concludes the proof.
\end{proof}

\begin{lemma}\label{lm_u1x10}
	If the sequence $\{\xi_k\}$ has a continuous asymptotic distribution function $\rho$, then
	defining $v(x,t):= \rho(u(x,t))$ one has
	\[
	\lim_{t\to 1^-} v(x,t)= x
	\]
	uniformly in $x\in [0,1]$.
	Hence in particular setting $v(x,1):= x$ for all $x\in [0,1]$, we get that
	$v$ is continuous over $[0,1]\times [1/2, 1]$.
\end{lemma}

\begin{proof}
For $y:=u(x,t)$ one has either $f(y,t)=x$, or $y$ is a jump point of $f(\cdot,t)$; in the latter case
$|f(y,t)-x|<1-t$ as well, because every jump of $f(\cdot,t)$ is smaller than $1-t$. Thus
	\[  |v(x,t)-x|=  |\rho(u(x,t))-x| \le |\rho(y)-f(y,t)| + |f(y,t)-x| \leq
	\|\rho-f(\cdot,t)\|_\infty+(1-t)\to 0
	\]
as $t\to  1^-$ by Lemma~\ref{lm_u1x0}, which proves the first assertion.
	The continuity of $v$ at the points with $t<1$ follows from Lemma~\ref{lm_uLip1} and the continuity of $\rho$, while
	the continuity of $v$ up to $t=1$ follows from the first assertion.
	This gives the second assertion and thus concludes the proof.
\end{proof}

The following lemma is crucial.

\begin{lemma}\label{lm_uCglob00}
	If the sequence $\{\xi_k\}$ has a continuous asymptotic distribution function $\rho$ such that
\begin{equation}\label{eq_rhoom0}
	\mathcal{L}^1(\{x\in [0,1]\colon \rho'(x) >0\}) >0,
\end{equation}
		where $\rho'$ stands for the derivative of $\rho$ (which exists a.e., since $\rho$ is nondecreasing),
	then there is no set $S\subset \R^2$ with  $\Hh(S)=0$ such that $A\cup S$ is connected.
\end{lemma}

\begin{proof}
By Lemma~\ref{lm_u1x10} the function $v:=\rho\circ u$ can be extended to a continuous function over the rectangle ${Q:=[0,1]\times [1/2, 1]}$.
Note also that
\begin{equation}\label{eq_rhoB}
\Hh(\rho(B))\le 1-\int_0^1\rho'(x)\,dx<1\qquad\text{for every Lebesgue null set } B\subset[0,1].
\end{equation}
Indeed, $\rho$ is nondecreasing as a pointwise limit of nondecreasing functions, and $\rho(0)=0$, $\rho(1)=1$. By Lebesgue's theorem on the differentiation of monotone functions, $\rho'\ge0$ is integrable and
\[\rho(b)-\rho(a)\ge\int_a^b\rho'(x)\,dx \quad\mbox{for $0\le a<b\le1$},
\]
so that the function $s(y):=\rho(y)-\int_0^y\rho'(x)\,dx$ is nondecreasing on $[0,1]$. Given $\varepsilon>0$, cover $B$ by a relatively
open set $U\subset[0,1]$
so small that $\int_U\rho'(x)\,dx<\varepsilon$ (this is possible since $\mathcal{L}^1(B)=0$ and $\rho'$ is integrable).
Write $U$ as the union of countably many disjoint intervals with endpoints $a_n<b_n$.
Since $\rho$ is continuous and nondecreasing, $\rho(B)$ is covered by the intervals $[\rho(a_n),\rho(b_n)]$, and therefore
\begin{align*}
\Hh(\rho(B))&\le\sum_n\bigl(\rho(b_n)-\rho(a_n)\bigr)=\sum_n\bigl(s(b_n)-s(a_n)\bigr)+\int_U\rho'(x)\,dx\\
&\le s(1)-s(0)+\varepsilon=1-\int_0^1\rho'(x)\,dx+\varepsilon.
\end{align*}
Since $\varepsilon>0$ is arbitrary, this gives the first inequality in~\eqref{eq_rhoB}, and the second one follows from~\eqref{eq_rhoom0}.

To prove the statement, suppose the contrary, i.e.\ the existence of such a set $S$. Without loss of generality we may assume
$S\subset Q$ (if not, the nearest-point projection $S'$ of $S$ onto the convex set $Q$ still has $\Hh(S')=0$, because this projection is $1$-Lipschitz, while $A\cup S'$ is still connected as the projection of $A\cup S$ onto $Q$, because the projection fixes $A\subset Q$). Since by Lemma~\ref{lm_uLip1}
$u$ is Lipschitz over
\[	Q_k:=[0,1]\times [1/2,1-1/k], \quad k\ge 3,\]
hence
$\Hh(u(S\cap Q_k))=0$,
which implies
\[
	\Hh(u(S\cap ([0,1]\times [1/2, 1)))) =
	\Hh(u(S\cap (\cup_k Q_k))) = \Hh(u(\cup_k (S\cap Q_k)))
	\leq \sum_k \Hh(u(S\cap Q_k)) =0,
\]
and hence, by~\eqref{eq_rhoB} applied to the null set $B:=u(S\cap ([0,1]\times [1/2, 1)))$,
\[
\Hh(v(S\cap ([0,1]\times [1/2, 1))))=\Hh(\rho(B))<1.
\]
On the other hand, let $B_1:=\{x\in[0,1]\colon (x,1)\in S\}$. Then $S\cap([0,1]\times\{1\})=B_1\times\{1\}$,
so that $\Hh(B_1)\le\Hh(S)=0$. Since $v(x,1)=x$, we get
\[
\Hh(v(S\cap ([0,1]\times \{1\})))=\Hh(B_1)=0.
\]
	Combining these two estimates, we get
\[
\Hh(v(S))\leq \Hh(v(S\cap ([0,1]\times [1/2, 1)))) + \Hh(v(S\cap ([0,1]\times \{1\})))<1.
\]
But by Lemma~\ref{lm_ucount1} $u(A)=D$ is countable, hence so is $v(A)=\rho(D)$, and thus $\Hh(v(A))=0$. Therefore
\[\Hh(v(A\cup S))\leq \Hh(v(A))+ \Hh(v(S)) <1.  \]
On the other hand, since $A\cup S$ is connected and $v$ is continuous on $Q$, the set $v(A\cup S)\subset\R$ is connected, i.e.\ an interval, and it contains the set $v(A)=\rho(D)$.
Since $\rho$ is continuous and nondecreasing, we get
\[
\inf v(A)= \inf \rho(D)=\rho(\inf D)=0, \quad \sup v(A)= \sup \rho(D) =\rho(\sup D)=1,
\]
which implies
$\Hh(v(A\cup S))=1$. This contradiction
concludes the proof.
\end{proof}

We are able now to prove Theorem~\ref{thm:main}.
\begin{proof}[Proof of Theorem~\ref{thm:main}]
	The set $A$ is open by Lemma~\ref{lm_interv1} and clearly bounded.
	Let the sequence $\{\xi_k\}$ have a continuous
	asymptotic distribution function $\rho$ satisfying~\eqref{eq_rhoom0}.
	For instance, one can take $\xi_k:=\{k\alpha\}$ with $\alpha$ irrational, for which $\rho(y)=y$ by Weyl's equidistribution theorem~\cite{kuipers1974uniform}.
		By Lemma~\ref{lm_uCglob00}
	there is no set $S\subset \R^2$ with  $\Hh(S)=0$ such that $A\cup S$ is connected. On the other hand,
	$m(A)=0$ by Lemma~\ref{lm_mA0} as claimed.
\end{proof}

\begin{remark}
For $c\in(0,1)\setminus D$ the level set $\{u=c\}$ of the function $u$ from the proof of Theorem~\ref{thm:main} is the curve $\{(f(c,t),t):\ 1/2\le t<1\}$, and by Lemma~\ref{lm_u1x0} its closure is
\[
\{(f(c,t),t):\ 1/2\le t<1\}\cup\{(\rho(c),1)\}.
\]
This closure joins the bottom and the top sides of the rectangle $[0,1]\times[1/2,1]$, and the curve separates the components $A_k$ with $\xi_k<c$ from those with $\xi_k>c$. A sample of these curves for an equidistributed sequence $\{\xi_k\}$ is shown in Figure~\ref{fig:first-hundred}.
\end{remark}

It is curious to observe that the condition~\eqref{eq_rhoom0} in Lemma~\ref{lm_uCglob00} cannot be dropped: in fact, 
Proposition~\ref{prop:sharp} below 
together
with Lemma~\ref{lm_uCglob00},  shows that for a continuous $\rho$ the
infimum $m(A)=0$ is attained, if and only if $\rho'=0$ a.e.

\begin{proposition}\label{prop:sharp}
	Let $\{\xi_k\}$ have a continuous asymptotic distribution function
	$\rho$ with $\rho'=0$ a.e., for instance the Cantor function or the strictly
	increasing Minkowski question mark function~$?(x)$.
	Then there is a set $S\subset \R^2$ with $\Hh(S)=0$ such that $S\cup A$ is connected, i.e.\ the infimum $m(A)=0$ is attained.
\end{proposition}

\begin{figure}[ht]
	\centering
	\includegraphics[width=\textwidth]{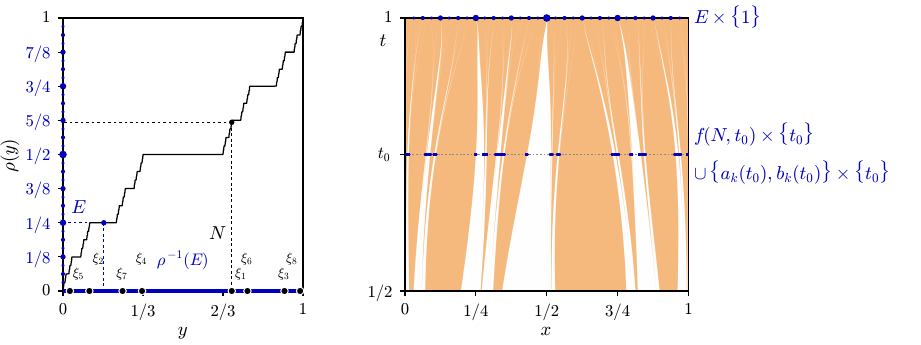}
	\caption{An example of the set $S$ from Proposition~\ref{prop:sharp} when $\rho$ is the Cantor function. Left: the graph of $\rho$ with the set $E$ on the vertical axis and the sets $\rho^{-1}(E)$ (blue) and $N$ (black) on the horizontal axis. Right: the corresponding set $A$ (orange) and the set $S$ (blue) with $t_0=3/4$.}
	\label{fig:cantor}
\end{figure}

\begin{proof}
	The sets $E:=\rho(\{\rho'=0\})$ and $N:=[0,1]\setminus\rho^{-1}(E)$ are Lebesgue null sets (see Step~1 below).
	Fix $t_0\in(1/2,1)$ and let
	\[
	S:=(E\times\{1\})\cup\bigl(f(N,t_0)\times\{t_0\}\bigr)\cup
	\{(a_k(t_0),t_0),(b_k(t_0),t_0):\ k\in\N\}.
	\]
	Figure~\ref{fig:cantor} shows $A$ and $S$ when $\rho$ is the Cantor function.
	We show that $S$ has zero length, while $A\cup S$ is connected.
	We divide the proof into several steps.

	\emph{Step 1}. Recall that $\rho$ is nondecreasing, $\rho(0)=0$ and $\rho(1)=1$. Let
	\[
	Z:=\{y\in[0,1]\colon \rho'(y)=0\},
	\qquad\mbox{so that}\qquad E=\rho(Z),\quad \mathcal{L}^1([0,1]\setminus Z)=0.
	\]
	The following assertions hold true.
	\begin{itemize}
		\item[(i)] $\mathcal{L}^1(E)=\mathcal{L}^1(N)=0$. Indeed, $\mathcal{L}^1(\rho(Z))=0$, because a function maps
		the set where its derivative vanishes onto a Lebesgue null set~\cite[chapter~VII, lemma~6.3]{Saks1937};
		and $N\subset[0,1]\setminus Z$, because $Z\subset\rho^{-1}(E)$.
		\item[(ii)] If $z\in[0,1]\setminus E$, then $\rho^{-1}(z)=\{c\}$ with $c\in N=[0,1]\setminus\rho^{-1}(E)$.
		Indeed, if $\rho(c_1)=\rho(c_2)=z$ with $c_1<c_2$, then $\rho=z$ on $[c_1,c_2]$, so that
		$(c_1,c_2)\subset Z$ and $z\in\rho(Z)=E$, contrary to the choice of $z$.
		\item[(iii)] $N\subset\bar D$. Indeed, if $(c-\delta,c+\delta)\cap D=\emptyset$ for some $\delta>0$,
		then $\rho$ is constant on $(c-\delta,c+\delta)\cap[0,1]$ by the definition of $\rho$, so that
		$c\in Z$, $\rho(c)\in E$ and $c\notin N$.
		\item[(iv)] $\overline{\rho(D)}=[0,1]$. Indeed, by (ii) and (iii) every $z\in[0,1]\setminus E$ equals
		$\rho(c)$ for some $c\in N\subset\bar D$, so that $z\in\overline{\rho(D)}$ by the continuity of $\rho$;
		and $[0,1]\setminus E$ is dense in $[0,1]$ by (i).
	\end{itemize}

	\emph{Step 2}. We show that $S$ has zero length. In fact,
		\[
		\Hh(E\times\{1\})=\mathcal{L}^1(E)=0\quad\mbox{by~(i)},
		\]
		and the
	endpoints of the intervals $I_k(t_0)$ form a countable set.
Further, the function
	$f(\cdot,t_0)$ is the sum of the linear function $y\mapsto (1-t_0)y$ and a pure jump
	function, and its image does not meet the intervals $I_k(t_0)$ formed by its
	jumps. Hence for every interval $(a,b)\subset[0,1]$ one has
	\[ \mathcal{L}^1(f((a,b),t_0)) =(1-t_0)(b-a).
	\]
	Since $N$ is a Lebesgue null set, it can be covered by intervals of arbitrarily small total length,
	and therefore $\mathcal L^1(f(N,t_0))=0$.
     Thus $\Hh(S)=0$ as claimed.

	\emph{Step 3.}
	Let $v$ be the continuous function on
	$Q:=[0,1]\times[1/2,1]$ from Lemma~\ref{lm_u1x10}. For $z\in[0,1]$ let
	\[
	Y_z:=\{v=z\}\cap(A\cup S).
	\]
	We show that the latter set is nonempty and connected for every $z\in[0,1]$.
	To this aim observe that since $f(\cdot,t)$ is
	strictly increasing, $u(f(c,t),t)=c$ for $c\in[0,1]$; besides, $u=\xi_k$ on
	$A_k$ by Lemma~\ref{lm_ucount1} and at both endpoints of $I_k(t)$ by the
	definition of $u$. Hence $v=\rho(\xi_k)$ on $A_k$ and at the endpoints of
	$I_k(t_0)$,
	\[v(f(c,t_0),t_0)=\rho(u(f(c,t_0),t_0))=\rho(c),\] and $v(z,1)=z$.
    Thus,
	\begin{itemize}
		\item[(A)] 	if $z\in E$, then $Y_z$ consists of the point $(z,1)$ and of the sets
		$\bar A_k\cap(A\cup S)$ with $\rho(\xi_k)=z$ (since $v(f(N,t_0),t_0)=\rho(N)\subset [0,1]\setminus E$). Each of these sets lies between $A_k$
		and $\bar A_k$, hence is connected, and also contains $(z,1)$, because
		\[
		\rho(\xi_k) = \lim_{t\to 1^-} f(\xi_k,t) = \lim_{t\to 1^-} b_k(t)\quad\mbox{by Lemma~\ref{lm_u1x0},}
		\]
		which gives $(z,1)=(\rho(\xi_k),1) \in \bar A_k\cap([0,1]\times\{1\})$.
	\item[(B)]  if $z\notin E$, then $\rho^{-1}(z)=\{c\}$ with $c\in N$ by (ii), and $Y_z$ is
	the point $(f(c,t_0),t_0)$ if $c\notin D$, while
	$Y_z=A_m\cup\{(a_m(t_0),t_0),(b_m(t_0),t_0)\}$ if $c=\xi_m$,
	\end{itemize}
which gives the claim.

	\emph{Step 4}. We show a couple of auxiliary properties of $S$. Namely,
	\begin{itemize}
		\item[(a)] $S\subset\bar A$. Indeed, the endpoints of $I_k(t_0)$ lie in
		$\bar A_k$. A point $(z,1)$ with $z\in E$ is the limit of points
		$(\rho(\xi_{k_n}),1)\in\bar A_{k_n}$ with $\rho(\xi_{k_n})\to z$, which exist
		by (iv). A point $(f(c,t_0),t_0)$ with $c\in N\cap D$ is an endpoint of some
		$I_m(t_0)$; for $c\in N\setminus D$ we take $\xi_{k_n}\to c$, which exist by
		(iii): then the intervals $I_{k_n}(t_0)\times\{t_0\}\subset A_{k_n}$ tend to
		$(f(c,t_0),t_0)$, since $f(\cdot,t_0)$ is continuous at $c\notin D$,
		\item[(b)] if $\rho(\xi_{k_n})\to z$, then the fibres $Y_{\rho(\xi_{k_n})}$
		contain points $q_n$ with a subsequence converging to a point of $Y_z$. Indeed,
		recall from Step~3 that $v=\rho(\xi_k)$ on $A_k$ and at the endpoints of $I_k(t_0)$,
		so that the fibre $Y_{\rho(\xi_k)}$ contains $A_k$ and the point $(b_k(t_0),t_0)\in S$.
		We consider separately two cases.
		\begin{itemize}
			\item[(b.1)] 	If $z\in E$, take $q_n\in A_{k_n}$ with second coordinate tending to $1$.
			The points $q_n$ lie in the compact set $Q$, and each limit point of $\{q_n\}$ has the form $(x,1)$.
			Since $v$ is continuous on $Q$, $v(q_n)=\rho(\xi_{k_n})\to z$ and $v(x,1)=x$, we get $x=z$,
			i.e.\ $q_n\to(z,1)$. Finally, $(z,1)\in Y_z$, because $(z,1)\in E\times\{1\}\subset S$ and $v(z,1)=z$.
			If $z\notin E$, take $q_n:=(b_{k_n}(t_0),t_0)$ and let
			$(x,t_0)$ be a limit point of $\{q_n\}$, which exists because $q_n\in[0,1]\times\{t_0\}$.
			Since $v$ is continuous and $v(q_n)=\rho(\xi_{k_n})\to z$, we have $v(x,t_0)=z$, i.e.\
			$\rho(u(x,t_0))=z$. Hence $u(x,t_0)=c$, where $\rho^{-1}(z)=\{c\}$ and $c\in N$ by~(ii). By~\eqref{eq_ueq1}, one has
			\[f(c^-,t_0)\le x\le f(c,t_0).\] 
			\item[(b.2)] 
			If $c\notin D$, this gives $x=f(c,t_0)$, so that
			$(x,t_0)\in f(N,t_0)\times\{t_0\}\subset S$. If $c=\xi_m$, this gives
			$x\in[a_m(t_0),b_m(t_0)]$, so that $(x,t_0)$ belongs either to $A_m$ or to $S$.
		\end{itemize}
			In both cases $(x,t_0)\in A\cup S$ and $v(x,t_0)=z$, i.e.\
		$(x,t_0)\in Y_z$.
	\end{itemize}

	\emph{Step 5}. We finally show that  $A\cup S$ is connected. To this aim let $U$ be an arbitrary nonempty relatively closed and open subset
	of $A\cup S$; we have to show that $U=A\cup S$. Let \[V:=\{z\in[0,1]\colon Y_z\subset U\}.\] Every fibre $Y_z$
	is nonempty and connected, hence lies either in $U$ or in its complement; thus
	$U=\bigcup_{z\in V}Y_z$ and $V\neq\emptyset$. We show that $V$ is closed. Let
	$z_n\in V$, $z_n\to z$, and for each $n$ fix a point $p\in Y_{z_n}\subset U$. By (a), $p\in A\cup S\subset\bar A$. Since
	$U$ is a relative neighbourhood of $p$ and $v$ is continuous at $p$, there is
	a point $p_n\in A\cap U$ with $|v(p_n)-z_n|<1/n$. Let $p_n\in A_{k_n}$. Then
	$A_{k_n}\subset U$, because $A_{k_n}$ is connected and meets $U$; hence also
	$Y_{\rho(\xi_{k_n})}\subset U$, and $\rho(\xi_{k_n})=v(p_n)\to z$ (recall that $v=\rho(\xi_k)$ on $A_k$). By (b), some
	points $q_n\in Y_{\rho(\xi_{k_n})}\subset U$ have a subsequence converging to a
	point of $Y_z$, and this point lies in $U$, since $U$ is relatively closed.
	Thus $Y_z$ meets $U$, so $Y_z\subset U$ and $z\in V$. The complement $(A\cup S)\setminus U$
	is also relatively closed and open in $A\cup S$, and
\[	[0,1]\setminus V=\{z\in[0,1]\colon Y_z\subset (A\cup S)\setminus U\},\] hence the same argument
	shows that also $[0,1]\setminus V$ is closed, which implies $V=[0,1]$, i.e.\ $U=A\cup S$, 
	showing the claim and hence concluding the proof.
\end{proof}

We prove now Proposition~\ref{prop:finite-components}.

	\begin{proof}[Proof of Proposition~\ref{prop:finite-components}]
Consider the compact  set
		\[
		C:=\bar A=\bigcup_{i=1}^n\bar{A}_i,
		\]
		where $A_1,\ldots,A_n$ are the connected components of $A$.
		Then $C$ has only finitely many connected components.  If $S\cup A$ is connected, then
		\[
		S\cup A\subset S\cup C\subset \overline{S\cup A},
		\]
		and every set lying between a connected set and its closure is connected.  Hence the same $S$ is admissible for the compact datum $C$, and therefore
		\(
		m(C)\le m(A).
		\)

		By the existence theorem~4.1 in~\cite{PaoliniStepanov2013}, there is a minimizer $S_0$ for $C$. If $m(A)=+\infty$, then every admissible set (for instance $S=X$, since $X$ is connected) is a minimizer for $A$, so we may assume $m(A)<+\infty$; then $\Hh(S_0)=m(C)\le m(A)<+\infty$.
		Replacing $S_0$ by $S_0\setminus C$ does not change the connected set $C\cup S_0$ and cannot increase its length, so we may assume $S_0\cap C=\varnothing$. Since $C$ has finitely many connected components, theorem~7.4 in~\cite{PaoliniStepanov2013}
		implies that $S_0$ also has only finitely many connected components,
		and that the closure of each of them is a finite geodesic embedded graph with endpoints on $C$, and with at most one endpoint on each connected component of $C$.
		Hence the set $P\subset C$ of all these endpoints is finite.

		A connected component of $C$ is a union of finitely many compact connected sets $\bar{A}_i$, and their intersection graph is connected (otherwise this component would split into two disjoint nonempty closed sets).
		For every pair $i\neq j$ with $\bar A_i\cap\bar A_j\neq\emptyset$ choose one point of this intersection, and let $F\subset C$ be the finite set of all points chosen in this way.
		The set
		\(
		A\cup F\cup P
		\)
		is then connected inside each connected component of $C$ (indeed, each set $A_i\cup\bigl((F\cup P)\cap\bar A_i\bigr)$ lies between $A_i$ and $\bar A_i$ and is therefore connected, and two such sets with $\bar A_i\cap\bar A_j\neq\emptyset$ share a point of $F$). Moreover, it contains every point where $S_0$ attaches to $C$.
		Namely, let $K$ be a connected component of $S_0$. Since $S_0\cup C$ is compact
		by theorem~5.1 in~\cite{PaoliniStepanov2013}, while $K$ is relatively closed in $S_0$, we have $\bar K\setminus K\subset C$,
		and every point of $\bar K\cap C$ is an endpoint of $\bar K$ by proposition~5.2 in~\cite{PaoliniStepanov2013},
		i.e.\ belongs to $P$. Thus $\bar K\subset S_0\cup P$, and for
		\[
		S':=S_0\cup F\cup P
		\]
		the set $A\cup S'$ is the union of finitely many connected sets, namely, of the sets $\bar K$ and of the sets
		$(A\cup F\cup P)\cap C'$, where $C'$ is a connected component of $C$. If $\bar K$ meets $C'$, then it meets
		$(A\cup F\cup P)\cap C'$ at a point of $P$. Since the compact connected sets $\bar K$ and $C'$ cover the connected set
		$C\cup S_0$, their intersection graph is connected, and hence so is the intersection graph of the sets $\bar K$ and
		$(A\cup F\cup P)\cap C'$. Therefore $A\cup S'$ is connected, i.e.\ $S'$
		is admissible for $A$, and $\Hh(S')=\Hh(S_0)=m(C)$, which implies
	    $m(A)\le m(C)$. Together with the reverse inequality above, we get $m(A)=m(C)$ and $S'$ is a minimizer for $A$, concluding the proof.
	\end{proof}

	\begin{remark}
		The finiteness of the number of components is used twice in the proof above: to have $\bar A=\bigcup_{i=1}^n\bar A_i$, and to conclude that the intersection graph is connected. Both fail for infinitely many components. For the set $A$ of Theorem~\ref{thm:main} with $\xi_k=\{k\alpha\}$ the sets $\bar A_k$ are pairwise disjoint, while $\bar A=[0,1]\times[1/2,1]$. Indeed, for every $t\in(1/2,1)$ the union of the intervals $I_k(t)$ is dense in $[0,1]$: if $x\in[0,1]$ is neither a point nor an endpoint of any $I_k(t)$, then by~\eqref{eq_ueq1} $x=f(c,t)$ with $c:=u(x,t)\notin D$; since $D$ is dense in $[0,1]$, there are $\xi_{k_j}\to c$, and $b_{k_j}(t)=f(\xi_{k_j},t)\to x$ by the continuity of $f(\cdot,t)$ at $c$. Thus $\bar A$ is connected, but it is not the union of the sets $\bar A_k$, and the intersection graph of the latter has no edges. Hence there are no points to choose in the intersections $\bar A_i\cap\bar A_j$, and the argument gives no connector of zero length.
	\end{remark}


\begin{thebibliography}{9}
		\bibitem{Paolini2012}
		E.~Paolini,
		\emph{Minimal connections: the classical Steiner problem and generalizations},
		Bruno Pini Mathematical Analysis Seminar \textbf{3}(1) (2012), 72--87.
		\bibitem{Teplitskaya2025}
		Y.~Teplitskaya,
		\emph{Open problems on Steiner trees and maximal distance minimizers},
		Journal of Convex Analysis \textbf{34}(1) (2027), 573--581;
		preprint arXiv:2511.18217v1 (2025).
		\bibitem{PaoliniStepanov2013}
		E.~Paolini and E.~Stepanov,
		\emph{Existence and regularity results for the Steiner problem},
		Calculus of Variations and Partial Differential Equations \textbf{46} (2013), 837--860.
		\bibitem{kuipers1974uniform}
		L.~Kuipers, H.~Niederreiter:
		{\it Uniform Distribution of Sequences},
		Wiley, New York (1974).
		\bibitem{Denjoy1932}
		A.~Denjoy,
		\emph{Sur les courbes définies par les équations différentielles
			à la surface du tore},
		Journal de Mathématiques Pures et Appliquées, Série 9,
		\textbf{11} (1932), 333--375.

		\bibitem{Chen2019}
		Y.-C.~Chen,
		\emph{Transitions and anti-integrable limits for multi-hole
			Sturmian systems and Denjoy counterexamples},
		Transactions of Mathematics and Its Applications
		\textbf{3} (2019), tnz002.

		\bibitem{Chen2026}
		Y.-C.~Chen,
		\emph{Transitions and anti-integrable limits for multi-hole
			Sturmian systems and Denjoy counterexamples. II. A gallery},
		Chaos \textbf{36} (2026), 013112.

		\bibitem{Saks1937}
		S.~Saks,
		{\it Theory of the Integral}, 2nd ed.,
		Monografie Matematyczne~7, G.~E.~Stechert, Warszawa--Lw\'ow (1937).
	\end{thebibliography}
\end{document}